\documentclass[12pt,reqno]{amsart}
\IfFileExists{CJKutf8.sty}{\usepackage{CJKutf8}}{}
\usepackage[T1]{fontenc}
\usepackage[utf8]{inputenc}
\usepackage{lmodern,amsmath,amssymb}
\usepackage[hidelinks]{hyperref}
\calclayout

\hypersetup{
  pdftitle={Maximal amenable masas in type II1 factors},
  pdfkeywords={II1 factor, maximal amenable subalgebra, masa,
    finite-dimensional approximation, separability}
}

\newtheorem{theorem}{Theorem}[section]
\newtheorem{lemma}[theorem]{Lemma}
\newtheorem{proposition}[theorem]{Proposition}
\numberwithin{equation}{section}
\newcommand{\vnt}{\mathbin{\bar\otimes}}
\DeclareMathOperator{\diag}{diag}

\title{Maximal amenable masas in type $\mathrm{II}_1$ factors}
 \author{Xinyan Cao}

\makeatletter
\@ifundefined{subjclassname@2020}{%
  \@namedef{subjclassname@2020}{%
    \textup{2020} Mathematics Subject Classification}%
}{}
\makeatother

\begin{document}

\begin{abstract}
In this paper, we prove that a type $\mathrm{II}_1$ factor with separable predual contains a maximal amenable masa if and only if it is nonamenable. The proof gives a local characterization of nonamenability for arbitrary type $\mathrm{II}_1$ factors in terms of finite-dimensional abelian subalgebras. We also construct nonseparable nonamenable type $\mathrm{II}_1$ factors in which every masa is properly contained in an amenable von Neumann subalgebra.
\end{abstract}
\maketitle

\section{Introduction}
Recall that a von Neumann subalgebra $\mathcal A$ of $\mathcal M$ is maximal amenable in $\mathcal M$ if it is amenable and is maximal among the amenable von Neumann subalgebras of $\mathcal M$. At the Baton Rouge Conference in 1967, Kadison asked whether every self-adjoint element of a type $\mathrm{II}_1$ factor is contained in a hyperfinite subfactor (see \cite[Introduction]{Shen}). Popa \cite{P83} answered this
question in the negative. More precisely, let $u$ be the canonical unitary
associated with a free generator of $\mathbb F_n$, $2\leqslant n<\infty$. Popa proved
that the maximal abelian self-adjoint subalgebra (usually abbreviated masa) $\mathcal A=W^*(u)$ of
$L(\mathbb F_n)$ is maximal amenable, that is, every amenable von Neumann subalgebra
$\mathcal P$ satisfying
\[
  \mathcal A\subseteq\mathcal P\subseteq L(\mathbb F_n)
\]
coincides with $\mathcal A$. In particular, if $h$ is a self-adjoint generator of
$\mathcal A$, then no hyperfinite subfactor of $L(\mathbb F_n)$ contains $h$.

Shen \cite{Shen} proved that the tensor product of finitely or
countably many generator masas is maximal amenable in the corresponding tensor product of free group factors. Cameron, Fang, Ravichandran and White~\cite{CFRW} proved that the radial masa in a free group factor is maximal amenable. More recently, Boutonnet and Popa \cite{BP} constructed a family of maximal amenable masas of radial type in free group factors.

In the early 1980s, Popa~\cite{P19} conjectured that every nonamenable type $\mathrm{II}_1$ factor with separable predual contains a maximal amenable masa. Popa \cite{P21} proved that every separable type $\mathrm{II}_1$ factor contains a coarse masa. The masa constructed there lies in a hyperfinite subfactor and hence admits a proper amenable extension. In this paper, we prove Popa's conjecture by constructing an increasing sequence of
finite-dimensional abelian subalgebras whose union generates a maximal amenable masa.

\begin{theorem}\label{thm:separable}
Let $\mathcal M$ be a separable type $\mathrm{II}_1$ factor. Then $\mathcal M$ contains a maximal
amenable masa if and only if $\mathcal M$ is nonamenable.
\end{theorem}

We next show that the separability assumption in
Theorem~\ref{thm:separable} is essential. Let $\mathcal N$ be a type $\mathrm{II}_1$ factor
and let $I$ be a set. For $J\subseteq I$, put
\begin{equation}\label{eq:tensor}
  \mathcal R_J=\mathop{\overline{\bigotimes}}_{j\in J}(M_2(\mathbb C),\operatorname{tr}_2),
  \qquad \mathcal M_J=\mathcal N\vnt\mathcal R_J,
\end{equation}
where $\operatorname{tr}_2$ is the normalized trace on $M_2(\mathbb C)$ and $\mathcal R_\varnothing=\mathbb C$.
We regard $\mathcal M_J$ as a von Neumann subalgebra of $\mathcal M_I$ in the usual way.

\begin{theorem}\label{thm:nonseparable}
Let $\mathcal N$ be a separable nonamenable type $\mathrm{II}_1$ factor and let $I$ be
uncountable. Then $\mathcal M_I$ is a nonseparable nonamenable type $\mathrm{II}_1$ factor
with no maximal amenable masa. More precisely, for every masa $\mathcal A$ in $\mathcal M_I$
there is a countable subset $J\subseteq I$ such that $\mathcal A_J=\mathcal A\cap\mathcal M_J$ is
a masa in $\mathcal M_J$ and
\[
  \mathcal A\subsetneq\mathcal A_J\vnt\mathcal R_{I\setminus J},
\]
where the algebra on the right is amenable.
\end{theorem}

\section{Proof of Theorem \ref{eq:tensor}}
In this section, let $(\mathcal M,\tau)$ be a type $\mathrm{II}_1$ factor. We write
\[
  \| x\|_2=\tau(x^*x)^{1/2}
\]
and denote by $\mathcal U(\mathcal M)$ the unitary group of $\mathcal M$. For a von Neumann subalgebra $\mathcal P\subseteq\mathcal M$, let $E_{\mathcal P}$ be the trace-preserving conditional expectation onto $\mathcal P$. We allow $\mathbb C1$ as a full matrix algebra.

We first prove the following finite-dimensional approximation lemma.

\begin{lemma}\label{lem:approx}
Let $\mathcal D\subseteq\mathcal Q\subseteq\mathcal M$ be von Neumann subalgebras. Suppose that
$\mathcal Q$ is amenable and $\mathcal D$ is finite-dimensional and abelian. Then for every
finite subset $X\subseteq\mathcal Q$ and every $\varepsilon>0$, there is a finite-dimensional
$*$-subalgebra $\mathcal F$ of $\mathcal M$ containing $\mathcal D$ such that
\begin{equation}\label{eq:approx}
  \lVert x-E_{\mathcal F}(x)\rVert_2<\varepsilon\qquad (x\in X).
\end{equation}
Moreover, if $\mathcal D=\mathbb C1$, then $\mathcal F$ can be chosen to be a full matrix algebra.
\end{lemma}

To prove Lemma~\ref{eq:approx}, we need the following three auxiliary lemmas. The following lemma will be used in the case $\mathcal D=\mathbb C1$.

\begin{lemma}\label{lem:matrix}
Let $\mathcal L\subseteq\mathcal M$ be a finite-dimensional $*$-subalgebra. Then there
exists an increasing sequence $(\mathcal L_n)_{n\geqslant1}$ of unital full matrix
subalgebras of $\mathcal M$ such that
\[
  \lim_{n\to\infty}\lVert x-E_{\mathcal L_n}(x)\rVert_2\leqslant\lVert x-E_{\mathcal L}(x)\rVert_2
  \qquad(x\in\mathcal M).
\]
\end{lemma}

\begin{proof}
By \cite[Proposition 4.2.6]{AP}, there exists a hyperfinite $\mathrm{II}_1$ subfactor
$\mathcal R_0$ of $\mathcal M$. Let $(f_{ij}^\ell)_{1\leqslant i,j\leqslant d_\ell}$,
$1\leqslant\ell\leqslant m$, be systems of matrix units for the simple summands
of $\mathcal L$. Since $\mathcal R_0$ is a type $\mathrm{II}_1$ factor, there exists a partition of
unity $(g_{ii}^\ell)_{\ell,i}$ in $\mathcal R_0$ satisfying
\[
  \tau(g_{ii}^\ell)=\tau(f_{ii}^\ell)
  \qquad(1\leqslant\ell\leqslant m,\ 1\leqslant i\leqslant d_\ell).
\]
For each $\ell$, the projections $(g_{ii}^\ell)_{i=1}^{d_\ell}$ are
mutually equivalent in $\mathcal R_0$ and hence extend to a system of matrix units
$(g_{ij}^\ell)_{i,j=1}^{d_\ell}$ in $\mathcal R_0$. Since
$\tau(g_{11}^\ell)=\tau(f_{11}^\ell)$, there exists a partial isometry $s_\ell\in\mathcal M$ such that $s_\ell^*s_\ell=g_{11}^\ell$ and $s_\ell s_\ell^*=f_{11}^\ell$.
Define
\[
  w=\sum_{\ell=1}^m\sum_{i=1}^{d_\ell}f^\ell_{i1}s_\ell g^\ell_{1i}.
\]
Then
\[
  w^*w=\sum_{\ell,i}g_{ii}^\ell=1,\quad
  ww^*=\sum_{\ell,i}f_{ii}^\ell=1\quad\text{and}\quad
  wg_{ij}^\ell w^*=f_{ij}^\ell.
\]
Consequently, $w\in\mathcal U(\mathcal M)$ and $\mathcal R=w\mathcal R_0w^*$ is a hyperfinite $\mathrm{II}_1$
subfactor of $\mathcal M$ containing $\mathcal L$. There exists an increasing sequence
$(\mathcal L_n)_{n\geqslant1}$ of unital full matrix subalgebras of $\mathcal R$ such that
\[
  \mathcal R=\left(\bigcup_{n\geqslant1}\mathcal L_n\right)''.
\]
Since $\bigcup_{n\geqslant1} L^2(\mathcal L_n)$ is dense in $L^2(\mathcal R)$, the orthogonal
projections $E_{\mathcal L_n}$ converge strongly to $E_{\mathcal R}$ on $L^2(\mathcal M)$. Therefore,
\[
  \lim_{n\to\infty}\lVert x-E_{\mathcal L_n}(x)\rVert_2
  =\lVert x-E_{\mathcal R}(x)\rVert_2\leqslant\lVert x-E_{\mathcal L}(x)\rVert_2\qquad (x\in\mathcal M).
\]
\end{proof}

For a partition of unity $p=(p_i)_{i=1}^r$ by projections in $\mathcal M$, let
\[
  h_p=\sum_i i p_i.
\]

\begin{lemma}\label{lem:partition}
Let $\mathcal L\subseteq\mathcal M$ be a finite-dimensional $*$-subalgebra and let $p=(p_i)_{i=1}^r$ be a partition of unity in $\mathcal M$. Then there exists a finite-dimensional $*$-subalgebra $\mathcal K$ with $\mathcal L\subseteq\mathcal K\subseteq\mathcal M$ that contains a partition of unity $q=(q_i)_{i=1}^r$ satisfying
\[
\tau(q_i)=\tau(p_i)\quad(1\leqslant i\leqslant r),\quad
\lVert h_p-h_q\rVert_2\leqslant 2\lVert h_p-E_{\mathcal L}(h_p)\rVert_2.
\]
\end{lemma}
\begin{proof}
Let $b=E_{\mathcal L}(h_p)$. Since $b$ is self-adjoint, there exist a partition $\mathcal J$ of a finite index set $I$ and systems of matrix units
$(e_{jk})_{j,k\in J}$, $J\in\mathcal J$, such that
\[
\mathcal L=\bigoplus_{J\in\mathcal J}\operatorname{span}\{e_{jk}:j,k\in J\},\quad
b=\sum_{j\in I}\lambda_j e_j,
\]
where $e_j=e_{jj}$ and $\lambda_j\in\mathbb R$. For each $J\in\mathcal J$, fix $j_0\in J$ and set $e=e_{j_0}$ and $v_j=e_{jj_0}$ for $j\in J$. Then
\[
v_j^*v_k=\delta_{jk}e,\quad v_jv_k^*=e_{jk}\quad(j,k\in J).
\]
Let $\mathcal A\subseteq e\mathcal M e$ be a diffuse abelian von Neumann subalgebra with unit $e$. Since
\[
\tau(p_i e_j)=\tau(e_j p_i e_j)\geqslant0,\quad
\sum_{i=1}^r\tau(p_i e_j)=\tau(e_j)=\tau(e)
\]
for each $j\in J$, there exist mutually orthogonal projections
$a_{1j},\ldots,a_{rj}\in\mathcal A$ satisfying
\[
\sum_{i=1}^r a_{ij}=e,\quad
\tau(a_{ij})=\tau(p_i e_j)\quad(1\leqslant i\leqslant r).
\]
Let $\mathcal B_J$ denote the $*$-subalgebra of $\mathcal A$ generated by $\{a_{ij}:1\leqslant i\leqslant r,\ j\in J\}$. Since these projections form a finite commuting family, $\mathcal B_J$ is finite-dimensional and abelian. By the matrix unit relations,
\[
  \mathcal K_J:=\operatorname{span}\{v_jav_k^*:j,k\in J,\ a\in\mathcal B_J\}
  \cong M_{|J|}(\mathbb C)\otimes\mathcal B_J.
\]
Moreover, $e\in\mathcal B_J$ implies that
\[
  e_{jk}=v_je v_k^*\in\mathcal K_J\qquad(j,k\in J).
\]
Consequently,
\[
  \mathcal K=\bigoplus_{J\in\mathcal J}\mathcal K_J
\]
is a finite-dimensional $*$-subalgebra of $\mathcal M$ containing $\mathcal L$.
For $1\leqslant i\leqslant r$, define
\[
  q_i=\sum_{j\in I}v_ja_{ij}v_j^*.
\]
The matrix unit relations and the orthogonality of the projections
$(a_{ij})_{i=1}^r$ imply that $q=(q_i)_{i=1}^r$ is a partition of unity
in $\mathcal K$. Furthermore,
\[
  \tau(q_i e_j)=\tau(v_ja_{ij}v_j^*)=\tau(a_{ij})=\tau(p_i e_j).
\]
Summing over $j\in I$, we have $\tau(q_i)=\tau(p_i)$ for
$1\leqslant i\leqslant r$. In addition,
\[
  \lVert h_q-b\rVert_2^2
  =\sum_{i=1}^r\sum_{j\in I}(i-\lambda_j)^2\tau(q_i e_j)
  =\sum_{i=1}^r\sum_{j\in I}(i-\lambda_j)^2\tau(p_i e_j)
  =\lVert h_p-b\rVert_2^2.
\]
Hence, by the triangle inequality, we have
\[
  \lVert h_p-h_q\rVert_2\leqslant\lVert h_p-b\rVert_2+\lVert h_q-b\rVert_2=2\lVert h_p-E_{\mathcal L}(h_p)\rVert_2.
\]
\end{proof}

We next give a quantitative form of unitary conjugacy for the two partitions
of unity obtained in Lemma~\ref{lem:partition}.

\begin{lemma}\label{lem:unitary}
Let $p=(p_i)_{i=1}^r$ and $q=(q_i)_{i=1}^r$ be partitions of unity in $\mathcal M$ satisfying $\tau(p_i)=\tau(q_i)$ for all $1\leqslant i\leqslant r$. Then there exists $u\in\mathcal U(\mathcal M)$ such that
\[
up_iu^*=q_i\quad(1\leqslant i\leqslant r),\quad
\lVert u-1\rVert_2\leqslant\sqrt2\lVert h_p-h_q\rVert_2.
\]
\end{lemma}
\begin{proof}
For each $1\leqslant i\leqslant r$, let $q_ip_i=w_i|q_ip_i|$ be the polar decomposition of $q_ip_i$. Since $w_i^*w_i\leqslant p_i$ and $w_iw_i^*\leqslant q_i$, the projections $p_i-w_i^*w_i$ and $q_i-w_iw_i^*$ satisfy
\[
\tau(p_i-w_i^*w_i)=\tau(q_i-w_iw_i^*).
\]
As $\mathcal M$ is a finite factor, there exists a partial isometry $v_i\in\mathcal M$
such that
\[
  v_i^*v_i=p_i-w_i^*w_i,\quad v_iv_i^*=q_i-w_iw_i^*.
\]
Let $u_i=w_i+v_i$. The orthogonality of the initial and final projections of $w_i$ and $v_i$ yields
\[
  u_i^*u_i=p_i,\quad u_iu_i^*=q_i,\quad u_i^*q_ip_i=|q_ip_i|.
\]
Consequently, $u=\sum_{i=1}^r u_i$ is a unitary in $\mathcal M$ satisfying $up_iu^*=q_i,\,\,(1\leqslant i\leqslant r)$. Since $u_i^*=p_i u_i^*q_i$ and $0\leqslant|q_ip_i|\leqslant1$, we have
\[
  \tau(u_i^*)=\tau(u_i^*q_ip_i)=\tau(|q_ip_i|)
  \geqslant\tau(|q_ip_i|^2)=\tau(p_iq_i).
\]
Moreover, $(p_iq_j)_{i,j=1}^r$ is orthogonal in $L^2(\mathcal M,\tau)$ and
\[
  h_p-h_q=\sum_{i,j=1}^r(i-j)p_iq_j.
\]
It follows that
\[
  \lVert h_p-h_q\rVert_2^2=\sum_{i,j=1}^r(i-j)^2\tau(p_iq_j).
\]
Since $\tau(p_iq_j)=\lVert p_iq_j\rVert_2^2\geqslant0$ and $(i-j)^2\geqslant1$ whenever
$i\ne j$, we obtain
\begin{align*}
  \lVert u-1\rVert_2^2&=2-2\operatorname{Re}\tau(u^*)
  \leqslant 2-2\sum_{i=1}^r\tau(p_iq_i)=2\sum_{i\ne j}\tau(p_iq_j)\\
  &\leqslant 2\sum_{i,j=1}^r(i-j)^2\tau(p_iq_j)=2\lVert h_p-h_q\rVert_2^2.
\end{align*}
\end{proof}

\begin{proof}[Proof of Lemma~\ref{lem:approx}]
Let $p=(p_i)_{i=1}^r$ be the family of minimal projections of $\mathcal D$ and
set $Y=X\cup\{h_p\}$. Choose $\eta>0$ such that
\[
  (1+4\sqrt2\| x\|)\eta<\varepsilon\qquad(x\in X).
\]
Let $\mathcal Q_0=W^*(Y,1)\subseteq\mathcal Q$. Since $Y$ is finite, $\mathcal Q_0$ has separable predual. Moreover, $\mathcal Q_0$ is amenable because it is the range of the trace-preserving conditional expectation from $\mathcal Q$ onto $\mathcal Q_0$.
By Connes' theorem \cite{C76}, there exists a unital finite-dimensional $*$-subalgebra $\mathcal L\subseteq\mathcal Q_0$ such that
\[
\|y-E_{\mathcal L}(y)\|_2<\eta\quad(y\in Y).
\]
Suppose first that $\mathcal D=\mathbb C1$. By Lemma~\ref{lem:matrix}, there exists an increasing sequence $(\mathcal L_n)_{n\geqslant1}$ of unital full matrix subalgebras of $\mathcal M$ such that
\[
\lim_{n\to\infty}\|x-E_{\mathcal L_n}(x)\|_2
\leqslant\|x-E_{\mathcal L}(x)\|_2<\varepsilon\quad(x\in X).
\]
Since $X$ is finite, there exists $n_0\geqslant1$ such that $\mathcal F=\mathcal L_{n_0}$ satisfies \eqref{eq:approx}. Suppose now that $\mathcal D\ne\mathbb C1$.
By Lemma~\ref{lem:partition}, there exists a finite-dimensional
$*$-subalgebra $\mathcal K$ of $\mathcal M$ containing $\mathcal L$ and a partition of unity $q=(q_i)_{i=1}^r$ such that
\[
  \tau(q_i)=\tau(p_i)\quad(1\leqslant i\leqslant r),\quad
  \|h_p-h_q\|_2\leqslant2\|h_p-E_{\mathcal L}(h_p)\|_2<2\eta.
\]
By Lemma~\ref{lem:unitary}, there is a unitary $u\in\mathcal U(\mathcal M)$ satisfying
\[
  up_iu^*=q_i\quad(1\leqslant i\leqslant r),\quad
  \|u-1\|_2\leqslant\sqrt2\|h_p-h_q\|_2<2\sqrt2\eta.
\]
Let $\mathcal F=u^*\mathcal K u$. Then $\mathcal F$ is a finite-dimensional $*$-subalgebra of
$\mathcal M$ and
\[
  \mathcal D=\operatorname{span}\{p_i:1\leqslant i\leqslant r\}
  =\operatorname{span}\{u^*q_i u:1\leqslant i\leqslant r\}\subseteq\mathcal F.
\]
Since $u^*\mathcal L u\subseteq\mathcal F$, the orthogonal projection property of
$E_{\mathcal F}$ and the unitary invariance of the $2$-norm imply that, for every
$x\in X$,
\begin{align*}
  \lVert x-E_{\mathcal F}(x)\rVert_2&\leqslant\lVert x-u^*E_{\mathcal L}(x)u\rVert_2=\lVert uxu^*-E_{\mathcal L}(x)\rVert_2\\
  &\leqslant\lVert x-E_{\mathcal L}(x)\rVert_2+\lVert ux-xu\rVert_2\\
  &\leqslant\lVert x-E_{\mathcal L}(x)\rVert_2+2\lVert x\rVert\lVert u-1\rVert_2\\
  &<(1+4\sqrt2\lVert x\rVert)\eta<\varepsilon.
\end{align*}
This establishes \eqref{eq:approx}.
\end{proof}

We next combine Lemma~\ref{lem:approx} with Haagerup's criterion
\cite[Lemma 2.3]{H85}.

\begin{lemma}\label{lem:haagerup}
Let $\mathcal S$ be a nonamenable type $\mathrm{II}_1$ factor and let $0<\rho<1$.
Then there exist a unital full matrix subalgebra $\mathcal F\subseteq\mathcal S$ and
a unitary $x\in\mathcal U(\mathcal S)$ with finite spectrum such that
\[
  \lVert x-E_{\mathcal G}(x)\rVert_2\geqslant\rho
\]
for every amenable von Neumann subalgebra $\mathcal G$ of $\mathcal S$ containing $\mathcal F$.
\end{lemma}

\begin{proof}
Since $\mathcal S$ is a nonamenable factor, it is noninjective and its only nonzero central projection is $1$. Applying the contrapositive of \cite[Lemma 2.3]{H85} with $\gamma=1-\rho^2$,
there exist unitaries $u_1,\ldots,u_m\in\mathcal U(\mathcal S)$ satisfying
\[
  \left\|\sum_{i=1}^m u_i\otimes\overline{u_i}\right\|_{\min}
  <(1-\rho^2)m.
\]
By the spectral theorem, the unitaries with finite spectrum are norm dense in $\mathcal U(\mathcal S)$. Since
\[
\| u\otimes\overline u-v\otimes\overline v\|_{\min}
\leqslant2\| u-v\|\quad(u,v\in\mathcal U(\mathcal S)),
\]
the strict inequality above ensures that the $u_i$ can be chosen to have finite spectrum. Let $\mathcal L\subseteq\mathcal S$ be a unital full matrix subalgebra. Since $\mathcal L$ is finite-dimensional, the representation
\[
\pi_{\mathcal L}:\mathcal L\otimes\overline{\mathcal L}\longrightarrow B(L^2(\mathcal L)),
\quad \pi_{\mathcal L}(a\otimes\overline b)\xi=a\xi b^*,
\]
is continuous with respect to the minimal tensor norm. Let $\omega_{\mathcal L}$
denote the vector state associated with $1\in L^2(\mathcal L)$ under this
representation. Then
\[
  \omega_{\mathcal L}(a\otimes\overline b)=\tau(ab^*)\qquad(a,b\in\mathcal L).
\]
Since $E_{\mathcal L}\otimes\overline{E_{\mathcal L}}$ is unital and completely positive,
the functional
\[
  \varphi_{\mathcal L}=\omega_{\mathcal L}\circ(E_{\mathcal L}\otimes\overline{E_{\mathcal L}})
\]
defines a state on $\mathcal S\otimes_{\min}\overline{\mathcal S}$. Consequently,
\begin{equation}\label{eq:haagerup}
  \sum_{i=1}^m\lVert E_{\mathcal L}(u_i)\rVert_2^2
  =\varphi_{\mathcal L}\left(\sum_{i=1}^m u_i\otimes\overline{u_i}\right)
  \leqslant\left\|\sum_{i=1}^m u_i\otimes\overline{u_i}\right\|_{\min}
  <(1-\rho^2)m.
\end{equation}
Let $k$ be the largest integer in $\{0,\ldots,m\}$ for which there exists a unital full matrix subalgebra $\mathcal F\subseteq\mathcal S$ satisfying
\[
\|u_i-E_{\mathcal F}(u_i)\|_2<\rho\qquad(1\leqslant i\leqslant k).
\]
By \eqref{eq:haagerup} and the orthogonal projection property of $E_{\mathcal L}$, we have
\[
  \sum_{i=1}^m\lVert u_i-E_{\mathcal L}(u_i)\rVert_2^2
  =m-\sum_{i=1}^m\lVert E_{\mathcal L}(u_i)\rVert_2^2>m\rho^2
\]
for every unital full matrix subalgebra $\mathcal L\subseteq\mathcal S$. Hence $k<m$.
Fix such an $\mathcal F$ and set $x=u_{k+1}$. Suppose, towards a contradiction,
that there exists an amenable von Neumann subalgebra $\mathcal G$ of $\mathcal S$
containing $\mathcal F$ such that
\[
  \lVert x-E_{\mathcal G}(x)\rVert_2<\rho.
\]
Since $\mathcal F\subseteq\mathcal G$, we have
\[
  \lVert u_i-E_{\mathcal G}(u_i)\rVert_2\leqslant\lVert u_i-E_{\mathcal F}(u_i)\rVert_2<\rho
  \qquad(1\leqslant i\leqslant k).
\]
Thus
\[
  \varepsilon:=\rho-\max_{1\leqslant i\leqslant k+1}\lVert u_i-E_{\mathcal G}(u_i)\rVert_2>0.
\]
Applying Lemma~\ref{lem:approx} with $\mathcal D=\mathbb C1$ to the finite subset $\{E_{\mathcal G}(u_i):1\leqslant i\leqslant k+1\}$ of $\mathcal G$, there is a unital full matrix subalgebra $\mathcal L\subseteq\mathcal S$ such that
\[
  \lVert E_{\mathcal G}(u_i)-E_{\mathcal L}(E_{\mathcal G}(u_i))\rVert_2<\varepsilon\quad(1\leqslant i\leqslant k+1).
\]
It follows that, for every $1\leqslant i\leqslant k+1$,
\begin{align*}
  \lVert u_i-E_{\mathcal L}(u_i)\rVert_2&\leqslant\lVert u_i-E_{\mathcal L}(E_{\mathcal G}(u_i))\rVert_2\\
  &\leqslant\lVert u_i-E_{\mathcal G}(u_i)\rVert_2+\lVert E_{\mathcal G}(u_i)-E_{\mathcal L}(E_{\mathcal G}(u_i))\rVert_2\\
  &<\lVert u_i-E_{\mathcal G}(u_i)\rVert_2+\varepsilon\leqslant\rho.
\end{align*}
This contradicts the maximality of $k$.
\end{proof}

Let $\mathcal S$ be a type $\mathrm{II}_1$ factor with normalized trace $\tau$, and let
$\{e_{ij}\}_{i,j=1}^3$ denote the standard matrix units of $M_3(\mathbb C)$.
Let $\mathcal P\subseteq M_3(\mathcal S)$ be a von Neumann subalgebra containing
$e_{ii}\otimes1$ for $1\leqslant i\leqslant3$. For $1\leqslant i,j\leqslant3$, define
\[
\mathcal P_{ij}=\{z\in\mathcal S:e_{ij}\otimes z\in\mathcal P\}.
\]
The matrix unit relations imply that
\[
\mathcal P_{ij}^*=\mathcal P_{ji},\quad \mathcal P_{ij}\mathcal P_{jk}\subseteq\mathcal P_{ik}.
\]
By the $\mathcal P$-bimodularity of $E_{\mathcal P}$, there exist linear contractions
$E_{ij}:\mathcal S\to\mathcal P_{ij}$ determined by
\[
  E_{\mathcal P}(e_{ij}\otimes z)=e_{ij}\otimes E_{ij}(z)\quad(z\in\mathcal S).
\]
In particular,
\begin{equation}\label{eq:bimodule}
  E_{ij}(azb)=aE_{ij}(z)b
  \qquad(a\in\mathcal P_{ii},\ z\in\mathcal S,\ b\in\mathcal P_{jj}).
\end{equation}
Let
\[
  d_{ij}=\lVert 1-E_{ij}(1)\rVert_{2,\mathcal S},
\]
where $\lVert \cdot\rVert_{2,\mathcal S}$ denotes the $2$-norm induced by $\tau$. Since
$E_{ij}(z)^*=E_{ji}(z^*)$ for every $z\in\mathcal S$, we have $d_{ij}=d_{ji}$.
Recall that two von Neumann subalgebras $\mathcal D_1$ and $\mathcal D_2$ of $\mathcal S$ are
said to be orthogonal if
\[
  \tau(ab)=\tau(a)\tau(b)\qquad(a\in\mathcal D_1,\ b\in\mathcal D_2).
\]

The following lemma provides the estimate needed to replace the full
matrix subalgebra in Lemma~\ref{lem:haagerup} by a finite-dimensional
abelian subalgebra.

\begin{lemma}\label{lem:blocks}
Let $\mathcal F\subseteq\mathcal S$ be a unital full matrix subalgebra and let $\mathcal D_1$ and
$\mathcal D_2$ be orthogonal masas in $\mathcal F$. Suppose that $\mathcal P$ is amenable and that
$\mathcal D_i\subseteq\mathcal P_{ii}$ for $i=1,2$. Then there exists an amenable von
Neumann subalgebra $\mathcal G$ with $\mathcal F\subseteq\mathcal G\subseteq\mathcal S$ such that
\[
  \lVert x-E_{\mathcal G}(x)\rVert_2\leqslant2(d_{21}+d_{32})
  \qquad(x\in\mathcal P_{33},\ \lVert x\rVert\leqslant1).
\]
\end{lemma}

\begin{proof}
Let $\mathcal F\cong M_n(\mathbb C)$ and let $p_1,\ldots,p_n$ and $q_1,\ldots,q_n$ be
the minimal projections of $\mathcal D_1$ and $\mathcal D_2$, respectively. Let
$a=E_{21}(1)$. Since
\[
  \sum_{j=1}^n\lVert (1-a)p_j\rVert_2^2=\lVert 1-a\rVert_2^2=d_{21}^2,
\]
there exists $p\in\{p_1,\ldots,p_n\}$ satisfying
\[
n\|(1-a)p\|_2^2\leqslant d_{21}^2.
\]
For each $1\leqslant i\leqslant n$, the minimality of $p$ and $q_i$ in $\mathcal F$
and the orthogonality of $\mathcal D_1$ and $\mathcal D_2$ imply that
\[
pq_ip=\frac{\tau(pq_i)}{\tau(p)}p=\frac1n p,\quad
q_i p q_i=\frac{\tau(pq_i)}{\tau(q_i)}q_i=\frac1n q_i.
\]
Let $v_i=\sqrt n\,q_i p$. Then
\[
  v_i^*v_j=\delta_{ij}p,\quad v_iv_i^*=q_i,\quad
  \sum_{i=1}^n v_iv_i^*=1.
\]
Hence $(v_iv_j^*)_{i,j=1}^n$ is a system of matrix units for $\mathcal F$.
The preceding relations induce a normal unital $*$-isomorphism
\[
\Phi:M_n(p\mathcal S p)\longrightarrow\mathcal S,\quad
[z_{ij}]\longmapsto\sum_{i,j=1}^n v_i z_{ij}v_j^*,
\]
whose inverse is given by
\[
\Phi^{-1}(z)=[v_i^*zv_j]_{i,j=1}^n\quad(z\in\mathcal S).
\]
Let $\mathcal H=p\mathcal P_{11}p$. Since
\[
  \mathcal H\cong(e_{11}\otimes p)\mathcal P(e_{11}\otimes p),
\]
the amenability of $\mathcal P$ implies that of $\mathcal H$. Consequently,
\[
  \mathcal G=\Phi(M_n(\mathcal H))
\]
is an amenable von Neumann subalgebra of $\mathcal S$ satisfying
\[
  \mathcal F=\Phi(M_n(\mathbb C p))\subseteq\mathcal G.
\]
By \eqref{eq:bimodule} and the contractivity of $E_{21}$,
\[
  a_i:=E_{21}(v_i)=\sqrt n\,q_iap\in q_i\mathcal P_{21}p,\quad
  \|a_i\|\leqslant1.
\]
Define
\[
  T=\sum_{i=1}^n a_i v_i^*.
\]
Since each $a_iv_i^*$ is a contraction in $q_i\mathcal S q_i$ and the
projections $q_i$ are mutually orthogonal, $T$ is a contraction.
Moreover, $Tv_i=a_i$ for every $i$. Then
\begin{align*}
  \lVert 1-T\rVert_2^2&=\sum_{i=1}^n\lVert (1-T)v_i\rVert_2^2
  =\sum_{i=1}^n\lVert v_i-a_i\rVert_2^2\\
  &=n\sum_{i=1}^n\lVert q_i(1-a)p\rVert_2^2
  =n\lVert (1-a)p\rVert_2^2\leqslant d_{21}^2.
\end{align*}
For every $y\in\mathcal P_{22}$, the relations among the spaces $\mathcal P_{ij}$ yield
\[
  v_i^*T^*yTv_j=a_i^*ya_j\in p\mathcal P_{11}p=\mathcal H\qquad(1\leqslant i,j\leqslant n).
\]
It follows from the expression for $\Phi^{-1}$ that
$T^*\mathcal P_{22}T\subseteq\mathcal G.$
Let $b=E_{32}(1)$ and $c=bT$. Since $b\in\mathcal P_{32}$, we have $b^*\mathcal P_{33}b\subseteq\mathcal P_{22}$, and hence
$c^*\mathcal P_{33}c\subseteq T^*\mathcal P_{22}T\subseteq\mathcal G$. Furthermore, $c$ is a contraction satisfying
\begin{align*}
  \lVert 1-c\rVert_2&\leqslant\lVert 1-b\rVert_2+\lVert b(1-T)\rVert_2\\
  &\leqslant\lVert 1-b\rVert_2+\lVert 1-T\rVert_2\\
  &\leqslant d_{32}+d_{21}.
\end{align*}
For every $x\in\mathcal P_{33}$ with $\lVert x\rVert\leqslant1$, we have $c^*xc\in\mathcal G$ and therefore
\begin{align*}
  \lVert x-E_{\mathcal G}(x)\rVert_2&\leqslant\lVert x-c^*xc\rVert_2\\
  &\leqslant\lVert (1-c^*)x\rVert_2+\lVert c^*x(1-c)\rVert_2\\
  &\leqslant2\lVert 1-c\rVert_2\\
  &\leqslant2(d_{21}+d_{32}).\qedhere
\end{align*}
\end{proof}

We apply Lemma~\ref{lem:blocks} twice, interchanging the two masas.

\begin{lemma}\label{lem:orderthree}
Let $\mathcal M$ be a nonamenable type $\mathrm{II}_1$ factor. Then there exist a
finite-dimensional abelian subalgebra $\mathcal B\subseteq\mathcal M$ and a unitary
$s\in\mathcal U(\mathcal M)$ with $s^3=1$ such that
\begin{equation}\label{eq:orderthree}
  \lVert s-E_{\mathcal P}(s)\rVert_2\geqslant\frac29
\end{equation}
for every amenable von Neumann subalgebra $\mathcal P$ of $\mathcal M$ containing $\mathcal B$.
\end{lemma}
\begin{proof}
Let $p\in\mathcal M$ be a projection with $\tau_{\mathcal M}(p)=1/3$ and set $\mathcal S=p\mathcal M p$. Identify $\mathcal M$ with $M_3(\mathcal S)$ equipped with the normalized trace
$\operatorname{tr}_3\otimes\tau_{\mathcal S}$. Since amenability is preserved under matrix amplification, $\mathcal S$ is a nonamenable type $\mathrm{II}_1$ factor. Let $\rho=2\sqrt2/3$. By Lemma~\ref{lem:haagerup}, there exist a unital full matrix subalgebra $\mathcal F\subseteq\mathcal S$ and a unitary $x\in\mathcal U(\mathcal S)$ with finite spectrum such that
\[
\|x-E_{\mathcal G}(x)\|_{2,\mathcal S}\geqslant\rho
\]
for every amenable von Neumann subalgebra $\mathcal G$ of $\mathcal S$ containing $\mathcal F$. Identify $\mathcal F$ with $M_n(\mathbb C)$. Let $\mathcal D_1$ be the diagonal masa in $\mathcal F$ and let $\mathcal D_2=W^*(v)$, where $v$ is the cyclic shift unitary in $M_n(\mathbb C)$. Since $v$ has simple spectrum, $\mathcal D_2$ is a masa in $\mathcal F$. Moreover,
\[
E_{\mathcal D_1}(v^k)=0\quad (1\leqslant k<n).
\]
As $\mathcal D_2=\operatorname{span}\{1,v,\ldots,v^{n-1}\}$, it follows that
\[
E_{\mathcal D_1}(b)=\tau_{\mathcal S}(b)1\quad (b\in\mathcal D_2).
\]
Thus $\mathcal D_1$ and $\mathcal D_2$ are orthogonal. Define
\[
\mathcal B=\diag(\mathcal D_1,\mathcal D_2,W^*(x)),\quad
s=(e_{21}+e_{32}+e_{13})\otimes1.
\]
Since $x$ has finite spectrum, $\mathcal B$ is a finite-dimensional abelian subalgebra of $\mathcal M$. The matrix unit relations imply that $s$ is a unitary satisfying $s^3=1$. Let $\mathcal P$ be an amenable von Neumann subalgebra of $\mathcal M$ containing $\mathcal B$. Then $e_{ii}\otimes1\in\mathcal P$ for $1\leqslant i\leqslant3$
and, in the notation of Lemma~\ref{lem:blocks},
\[
\mathcal D_1\subseteq\mathcal P_{11},\quad \mathcal D_2\subseteq\mathcal P_{22},\quad x\in\mathcal P_{33}.
\]
By the orthogonality of the matrix entries in $L^2(\mathcal M)$ and $d_{13}=d_{31}$, we have
\[
3\|s-E_{\mathcal P}(s)\|_{2,\mathcal M}^2=d_{21}^2+d_{32}^2+d_{31}^2.
\]
For each $(i,j)\in\{(1,2),(2,1)\}$, applying Lemma~\ref{lem:blocks} with the coordinates ordered as $(i,j,3)$ and the orthogonal masas $\mathcal D_i$ and $\mathcal D_j$, there is an amenable von Neumann subalgebra $\mathcal G_{ij}\subseteq\mathcal S$ containing $\mathcal F$ such that
\[
\rho\leqslant\|x-E_{\mathcal G_{ij}}(x)\|_{2,\mathcal S}\leqslant2(d_{ji}+d_{3j}),
\]
where the first inequality follows from the choice of $\mathcal F$ and $x$. Consequently,
\[
\rho\leqslant2(d_{21}+d_{32}),\quad\rho\leqslant2(d_{12}+d_{31}).
\]
Averaging these inequalities, using $d_{12}=d_{21}$, and applying the Cauchy--Schwarz inequality, we obtain
\[
\rho\leqslant2d_{21}+d_{32}+d_{31}\leqslant\sqrt6\,(d_{21}^2+d_{32}^2+d_{31}^2)^{1/2}
=3\sqrt2\,\|s-E_{\mathcal P}(s)\|_{2,\mathcal M}.
\]
Hence
\[
\|s-E_{\mathcal P}(s)\|_{2,\mathcal M}\geqslant\frac{\rho}{3\sqrt2}=\frac29.
\]
\end{proof}

We next apply \eqref{eq:orderthree} to estimate the rows of an
off-diagonal block.

\begin{lemma}\label{lem:rows}
Let $\mathcal F$ be a finite-dimensional $*$-subalgebra of a nonamenable type $\mathrm{II}_1$ factor $\mathcal M$ and let $\mathcal A$ be a masa in $\mathcal F$. If $p,q\in\mathcal A$ are
orthogonal projections, then there exists a finite-dimensional abelian subalgebra $\mathcal C$ of $\mathcal M$ containing $\mathcal A$ such that
\[
\|y-E_{\mathcal P}(y)\|_2\geqslant\frac19\|y\|_2\quad(y\in p\mathcal F q)
\]
for every amenable von Neumann subalgebra $\mathcal P$ of $\mathcal M$ containing $\mathcal C$.
\end{lemma}
\begin{proof}
For each nonzero projection $e\in\mathcal M$, let $\tau_e=\tau(e)^{-1}\tau|_{e\mathcal M e}$ denote the normalized trace on $e\mathcal M e$ and let $\|\cdot\|_{2,e}$ denote the corresponding $2$-norm. Suppose first that $\mathcal F$ is a full matrix
algebra. Let $\mathcal S=\mathcal F'\cap\mathcal M$. Since $\mathcal M=\mathcal F\vnt\mathcal S$, the relative commutant $\mathcal S$ is a nonamenable type $\mathrm{II}_1$ factor. By Lemma~\ref{lem:orderthree}, there exist a finite-dimensional abelian subalgebra $\mathcal B\subseteq\mathcal S$ and a unitary $s\in\mathcal U(\mathcal S)$ with $s^3=1$ such
that
\[
  \|s-E_{\mathcal G}(s)\|_{2,\mathcal S}\geqslant\frac29
\]
for every amenable von Neumann subalgebra $\mathcal G$ of $\mathcal S$ containing $\mathcal B$. Define
\[
\mathcal C=W^*(\mathcal A,p\mathcal B,qs).
\]
Since $p,q\in\mathcal A$, $pq=0$ and $\mathcal S$ commutes with $\mathcal F$, the algebras $\mathcal A$, $p\mathcal B$ and $W^*(qs)$ commute pairwise. Moreover, $qs$ is normal with finite spectrum, as $(qs)^3=q$. Consequently, $\mathcal C$ is a finite-dimensional abelian subalgebra of $\mathcal M$ containing $\mathcal A$. Let $\mathcal P$ be an amenable von Neumann subalgebra of $\mathcal M$ containing $\mathcal C$ and let $y\in p\mathcal F q$. Denote by $\mathcal E_p$ the family of minimal projections of $\mathcal A$ dominated by $p$. For each $e\in\mathcal E_p$, the minimality of $e$ in $\mathcal F$ implies that $e\mathcal F e=\mathbb C e$. Thus the map
\[
  \theta_e:\mathcal S\longrightarrow e\mathcal M e,\quad t\longmapsto et,
\]
is a trace-preserving $*$-isomorphism with respect to the normalized traces on $\mathcal S$ and $e\mathcal M e$. Since $e\mathcal P e$ is amenable and $e\mathcal B=ep\mathcal B\subseteq e\mathcal P e$, $\mathcal G_e=\theta_e^{-1}(e\mathcal P e)$ is an amenable von Neumann subalgebra of $\mathcal S$ containing $\mathcal B$. It follows that, for every $h\in e\mathcal P e$,
\[
\| es-h\|_2=\sqrt{\tau(e)}\,\|s-\theta_e^{-1}(h)\|_{2,\mathcal S}
\geqslant\sqrt{\tau(e)}\,\|s-E_{\mathcal G_e}(s)\|_{2,\mathcal S}
  \geqslant\frac29\sqrt{\tau(e)}.
\]
For each $e\in\mathcal E_p$, set $z=ey$ and $b=E_{\mathcal P}(z)$. By the $\mathcal P$-bimodularity of $E_{\mathcal P}$, we have
\[
  b=eE_{\mathcal P}(y)q\in e\mathcal P q.
\]
Since $zz^*\in e\mathcal F e=\mathbb C e$, we have
\[
  zz^*=\|z\|^2e,\quad \|z\|_2=\|z\|\sqrt{\tau(e)}.
\]
Furthermore, $zq=z$ and $s\in\mathcal F'\cap\mathcal M$ imply that
\[
  z(qs)z^*=zz^*s=\lVert z\rVert^2es.
\]
If $z\ne0$, applying the preceding estimate to
$h=\lVert z\rVert^{-2}b(qs)b^*\in e\mathcal P e$ and using $\lVert b\rVert\leqslant\lVert z\rVert$,
we obtain
\begin{align*}
  \frac29\lVert z\rVert^2\sqrt{\tau(e)}
  &\leqslant\lVert z(qs)z^*-b(qs)b^*\rVert_2\\
  &\leqslant\lVert (z-b)(qs)z^*\rVert_2+\lVert b(qs)(z-b)^*\rVert_2\\
  &\leqslant(\lVert z\rVert+\lVert b\rVert)\lVert z-b\rVert_2\\
  &\leqslant2\lVert z\rVert\lVert z-b\rVert_2.
\end{align*}
Hence
\[
  \lVert z-b\rVert_2\geqslant\frac19\lVert z\rVert\sqrt{\tau(e)}=\frac19\lVert z\rVert_2.
\]
The same inequality holds trivially for $z=0$. Since $\sum_{e\in\mathcal E_p}e=p$
and $z-b=e(y-E_{\mathcal P}(y))$, the orthogonality of the projections in $\mathcal E_p$
yields
\[
  \lVert y-E_{\mathcal P}(y)\rVert_2^2=\sum_{e\in\mathcal E_p}\lVert e(y-E_{\mathcal P}(y))\rVert_2^2
  \geqslant\frac1{9^2}\sum_{e\in\mathcal E_p}\lVert ey\rVert_2^2=\frac1{9^2}\lVert y\rVert_2^2.
\]
This proves the assertion when $\mathcal F$ is a full matrix algebra.

For the general case, let $c_1,\ldots,c_m$ be the minimal central
projections of $\mathcal F$. Since $\mathcal Z(\mathcal F)\subseteq\mathcal A$, we have $c_j\in\mathcal A$ for
every $1\leqslant j\leqslant m$. Each $c_j\mathcal M c_j$ is a nonamenable type $\mathrm{II}_1$ factor, and $c_j\mathcal F$ is a full matrix subalgebra of $c_j\mathcal M c_j$ with masa
$c_j\mathcal A$. Applying the first part of the proof to $c_j\mathcal F\subseteq c_j\mathcal M c_j$ with the orthogonal projections $c_jp,c_jq\in c_j\mathcal A$, there is a finite-dimensional abelian subalgebra $\mathcal C_j\subseteq c_j\mathcal M c_j$ containing $c_j\mathcal A$ such that
\[
  \lVert z-E_{\mathcal Q}(z)\rVert_{2,c_j}\geqslant\frac19\lVert z\rVert_{2,c_j}
  \qquad(z\in c_jp\mathcal F q)
\]
for every amenable von Neumann subalgebra $\mathcal Q$ of $c_j\mathcal M c_j$ containing
$\mathcal C_j$. Let
\[
  \mathcal C=\bigoplus_{j=1}^m\mathcal C_j.
\]
Then $\mathcal C$ is a finite-dimensional abelian subalgebra of $\mathcal M$ containing $\mathcal A$. Let $\mathcal P$ be an amenable von Neumann subalgebra of $\mathcal M$ containing
$\mathcal C$. For each $j$, we know $c_j\mathcal P c_j$ is amenable and contains $\mathcal C_j$. Since $c_j\in\mathcal P$, the restriction of $E_{\mathcal P}$ to $c_j\mathcal M c_j$
coincides with the trace-preserving conditional expectation onto
$c_j\mathcal P c_j$. For every $y\in p\mathcal F q$, the centrality of $c_j$ in $\mathcal F$
implies that $c_jy=c_jyc_j$. Consequently,
\[
  E_{c_j\mathcal P c_j}(c_jy)=E_{\mathcal P}(c_jy)=c_j E_{\mathcal P}(y).
\]
It follows that
\begin{align*}
  \lVert y-E_{\mathcal P}(y)\rVert_2^2&=\sum_{j=1}^m\lVert c_j(y-E_{\mathcal P}(y))\rVert_2^2
  =\sum_{j=1}^m\tau(c_j)\lVert c_jy-E_{c_j\mathcal P c_j}(c_jy)\rVert_{2,c_j}^2\\
  &\geqslant\frac1{9^2}\sum_{j=1}^m\tau(c_j)\lVert c_jy\rVert_{2,c_j}^2
  =\frac1{9^2}\lVert y\rVert_2^2.\qedhere
\end{align*}
\end{proof}

We now use Lemma~\ref{lem:approx} to treat a single element of $p\mathcal M q$.

\begin{lemma}\label{lem:single}
Let $\mathcal D$ be a finite-dimensional abelian subalgebra of a nonamenable type
$\mathrm{II}_1$ factor $\mathcal M$ and let $p,q\in\mathcal D$ be orthogonal projections. For every
$x\in p\mathcal M q$, there exists a finite-dimensional abelian subalgebra $\mathcal D_1$
of $\mathcal M$ containing $\mathcal D$ such that
\begin{equation}\label{eq:single}
  \lVert x-E_{\mathcal P}(x)\rVert_2\geqslant\frac1{19}\lVert x\rVert_2
\end{equation}
for every amenable von Neumann subalgebra $\mathcal P$ of $\mathcal M$ containing $\mathcal D_1$.
\end{lemma}

\begin{proof}
Let $x\in p\mathcal M q$ and set $\eta=\lVert x\rVert_2/19$. If \eqref{eq:single} holds for
every amenable von Neumann subalgebra of $\mathcal M$ containing $\mathcal D$, then
$\mathcal D_1=\mathcal D$ satisfies the required condition. Otherwise, there exists an
amenable von Neumann subalgebra $\mathcal P_0$ of $\mathcal M$ containing $\mathcal D$ such that
\[
  \lVert x-E_{\mathcal P_0}(x)\rVert_2<\eta.
\]
Let $z=E_{\mathcal P_0}(x)$ and $\varepsilon=\eta-\lVert x-z\rVert_2>0$.
Applying Lemma~\ref{lem:approx} to $\mathcal P_0$ with $X=\{z\}$, we obtain a finite-dimensional $*$-subalgebra $\mathcal F$ with $\mathcal D\subseteq\mathcal F\subseteq\mathcal M$
such that
\[
  \lVert z-E_{\mathcal F}(z)\rVert_2<\varepsilon.
\]
By the orthogonal projection property of $E_{\mathcal F}$,
\begin{align*}
  \lVert x-E_{\mathcal F}(x)\rVert_2&\leqslant\lVert x-E_{\mathcal F}(z)\rVert_2\\
  &\leqslant\lVert x-z\rVert_2+\lVert z-E_{\mathcal F}(z)\rVert_2\\
  &<\lVert x-z\rVert_2+\varepsilon=\eta.
\end{align*}
Let $y=E_{\mathcal F}(x)$. Since $p,q\in\mathcal D\subseteq\mathcal F$, by the $\mathcal F$-bimodularity of
$E_{\mathcal F}$, we have
\[
  y=E_{\mathcal F}(pxq)=pE_{\mathcal F}(x)q\in p\mathcal F q.
\]
Let $\mathcal A$ be a masa in $\mathcal F$ containing $\mathcal D$. By Lemma~\ref{lem:rows}, there exists a finite-dimensional abelian subalgebra $\mathcal D_1$ of $\mathcal M$
containing $\mathcal A$ such that
\[
  \lVert y-E_{\mathcal P}(y)\rVert_2\geqslant\frac19\lVert y\rVert_2
\]
for every amenable von Neumann subalgebra $\mathcal P$ of $\mathcal M$ containing $\mathcal D_1$. For any such $\mathcal P$, $I-E_{\mathcal P}$ is an orthogonal projection on
$L^2(\mathcal M)$ and is therefore contractive. Consequently,
\begin{align*}
  \lVert x-E_{\mathcal P}(x)\rVert_2&\geqslant\lVert y-E_{\mathcal P}(y)\rVert_2-\lVert (I-E_{\mathcal P})(x-y)\rVert_2
  \geqslant\frac19\lVert y\rVert_2-\lVert x-y\rVert_2\\
  &\geqslant\frac19\lVert x\rVert_2-\frac{10}{9}\lVert x-y\rVert_2
  >\frac19\lVert x\rVert_2-\frac{10}{9}\eta=\frac1{19}\lVert x\rVert_2.\qedhere
\end{align*}
\end{proof}

We are now ready to prove the local criterion for nonamenability.

\begin{proposition}\label{prop:local}
Let $\mathcal M$ be a type $\mathrm{II}_1$ factor. Then $\mathcal M$ is nonamenable if and only if
for every finite-dimensional abelian subalgebra $\mathcal D\subseteq\mathcal M$ and every
finite-dimensional linear subspace $V\subseteq\mathcal M$, there exists a
finite-dimensional abelian subalgebra $\mathcal D_1$ of $\mathcal M$ containing $\mathcal D$ such
that
\begin{equation}\label{eq:local}
  E_{\mathcal D_1}(x)=E_{\mathcal D}(x),\qquad
  \lVert x-E_{\mathcal D}(x)\rVert_2\leqslant20\,\lVert x-E_{\mathcal P}(x)\rVert_2\qquad(x\in V)
\end{equation}
for every amenable von Neumann subalgebra $\mathcal P$ of $\mathcal M$ containing $\mathcal D_1$.
\end{proposition}

\begin{proof}
Suppose first that $\mathcal M$ is nonamenable. Let $\mathcal D\subseteq\mathcal M$ be a
finite-dimensional abelian subalgebra and let $V\subseteq\mathcal M$ be a
finite-dimensional linear subspace. Let
\[
  W=(I-E_{\mathcal D})V.
\]
If $W=\{0\}$, then $\mathcal D_1=\mathcal D$ satisfies \eqref{eq:local}. Suppose that
$W\ne\{0\}$ and let $w_1,\ldots,w_m$ be a basis of $W$. For each minimal
projection $a$ of $\mathcal D$, let $\tau_a$ denote the normalized trace on
$a\mathcal M a$. Since $E_{\mathcal D}(w_j)=0$ for every $j$, the $\mathcal D$-bimodularity and
trace-preserving property of $E_{\mathcal D}$ imply that
\[
  \tau_a(aw_j a)=\frac{\tau(aE_{\mathcal D}(w_j)a)}{\tau(a)}=0
  \qquad(1\leqslant j\leqslant m).
\]
By \cite[Theorem 1.1]{WFY}, applied to $aw_1 a,\ldots,aw_m a$ in $a\mathcal M a$,
there exists a finite family $\mathcal E_a$ of mutually orthogonal nonzero
projections in $a\mathcal M a$ such that
\[
  \sum_{e\in\mathcal E_a}e=a,\qquad
  ew_je=0\qquad(e\in\mathcal E_a,\ 1\leqslant j\leqslant m).
\]
Let $\{e_1,\ldots,e_r\}=\bigcup_a\mathcal E_a$, where $a$ ranges over the minimal
projections of $\mathcal D$. Then $(e_i)_{i=1}^r$ is a partition of unity refining
the minimal projections of $\mathcal D$ and, by linearity,
\[
  e_iwe_i=0\qquad(w\in W,\ 1\leqslant i\leqslant r).
\]
In particular,
\[
  \mathcal D\subseteq\mathcal A_0:=\operatorname{span}\{e_1,\ldots,e_r\}.
\]
For every abelian von Neumann subalgebra $\mathcal A\subseteq\mathcal M$ containing $\mathcal A_0$,
the commutativity of $\mathcal A$ and the $\mathcal A$-bimodularity of $E_{\mathcal A}$ yield
\begin{equation}\label{eq:zero}
  E_{\mathcal A}(w)=\sum_{i=1}^r e_iE_{\mathcal A}(w)e_i
  =\sum_{i=1}^r E_{\mathcal A}(e_iwe_i)=0\qquad(w\in W).
\end{equation}
Let $\delta=1/19-1/20$. Since $W$ is finite-dimensional, its unit sphere
with respect to $\lVert \cdot\rVert_2$ is compact and hence admits a finite
$\delta$-net $Y$ contained in that sphere. For every $y\in Y$ and
$1\leqslant i\leqslant r$, we have
\[
  e_i y=e_i y(1-e_i)\in e_i\mathcal M(1-e_i).
\]
Enumerate $\{1,\ldots,r\}\times Y$ as $(i_k,y_k)_{k=1}^N$. Successive
applications of Lemma~\ref{lem:single} yield an increasing sequence
\[
  \mathcal A_0\subseteq\mathcal A_1\subseteq\cdots\subseteq\mathcal A_N\subseteq\mathcal M
\]
of finite-dimensional abelian subalgebras such that, for each
$1\leqslant k\leqslant N$,
\[
  \lVert e_{i_k}y_k-E_{\mathcal P}(e_{i_k}y_k)\rVert_2
  \geqslant\frac1{19}\lVert e_{i_k}y_k\rVert_2
\]
for every amenable von Neumann subalgebra $\mathcal P$ of $\mathcal M$ containing $\mathcal A_k$.
Indeed, at the $k$th step, the projections $e_{i_k}$ and $1-e_{i_k}$
belong to $\mathcal A_{k-1}$, so that Lemma~\ref{lem:single} applies to $e_{i_k}y_k$.
Let $\mathcal D_1=\mathcal A_N$ and let $\mathcal P$ be an amenable von Neumann subalgebra of
$\mathcal M$ containing $\mathcal D_1$. Since $\mathcal A_k\subseteq\mathcal P$ for every $k$, we have
\[
  \lVert e_i y-E_{\mathcal P}(e_i y)\rVert_2\geqslant\frac1{19}\lVert e_i y\rVert_2
  \qquad(y\in Y,\ 1\leqslant i\leqslant r).
\]
By the orthogonality of the projections $(e_i)_{i=1}^r$ and the
$\mathcal P$-bimodularity of $E_{\mathcal P}$, it follows that, for every $y\in Y$,
\[
  \lVert y-E_{\mathcal P}(y)\rVert_2^2=\sum_{i=1}^r\lVert e_i(y-E_{\mathcal P}(y))\rVert_2^2
  =\sum_{i=1}^r\lVert e_i y-E_{\mathcal P}(e_i y)\rVert_2^2
  \geqslant\frac1{19^2}\sum_{i=1}^r\lVert e_i y\rVert_2^2=\frac1{19^2}.
\]
For every $w\in W$ with $\lVert w\rVert_2=1$, there exists $y\in Y$ such that
$\lVert w-y\rVert_2\leqslant\delta$. Since $I-E_{\mathcal P}$ is an orthogonal projection on
$L^2(\mathcal M)$, its contractivity implies that
\begin{align*}
  \lVert w-E_{\mathcal P}(w)\rVert_2&\geqslant\lVert y-E_{\mathcal P}(y)\rVert_2-\lVert (I-E_{\mathcal P})(w-y)\rVert_2\\
  &\geqslant\frac1{19}-\lVert w-y\rVert_2\geqslant\frac1{19}-\delta=\frac1{20}.
\end{align*}
By homogeneity,
\[
  \lVert w\rVert_2\leqslant20\,\lVert w-E_{\mathcal P}(w)\rVert_2\qquad (w\in W).
\]
For each $x\in V$, let $w=x-E_{\mathcal D}(x)\in W$. Since $\mathcal D\subseteq\mathcal D_1$,
it follows from \eqref{eq:zero} that
\[
  E_{\mathcal D_1}(x)=E_{\mathcal D_1}(w)+E_{\mathcal D}(x)=E_{\mathcal D}(x).
\]
Moreover, the inclusion $\mathcal D\subseteq\mathcal P$ implies that
\[
  w-E_{\mathcal P}(w)=x-E_{\mathcal P}(x).
\]
Consequently,
\[
  \lVert x-E_{\mathcal D}(x)\rVert_2=\lVert w\rVert_2\leqslant20\,\lVert w-E_{\mathcal P}(w)\rVert_2=20\,\lVert x-E_{\mathcal P}(x)\rVert_2.
\]
This establishes \eqref{eq:local}.

Conversely, suppose that $\mathcal M$ satisfies the stated condition and that $\mathcal M$
is amenable. Let $\mathcal D=\mathbb C1$ and $V=\mathbb C x$ for some $x\in\mathcal M\setminus\mathbb C1$.
Since $\mathcal P=\mathcal M$ is amenable and contains $\mathcal D_1$, \eqref{eq:local} yields
\[
  \lVert x-\tau(x)1\rVert_2\leqslant20\,\lVert x-E_{\mathcal M}(x)\rVert_2=0.
\]
This contradicts the choice of $x$ and hence proves that $\mathcal M$ is nonamenable.
\end{proof}

\begin{proof}[Proof of Theorem~\ref{thm:separable}]
Suppose first that $\mathcal M$ is amenable. Then $\mathcal M$ itself is its unique
maximal amenable von Neumann subalgebra. Since $\mathcal M$ is nonabelian, no
abelian von Neumann subalgebra of $\mathcal M$ is maximal amenable.

Conversely, suppose that $\mathcal M$ is nonamenable. Since $\mathcal M$ has separable
predual, its operator norm unit ball admits a $\lVert \cdot\rVert_2$-dense sequence
$(x_n)_{n\geqslant1}$. Let $\mathcal D_0=\mathbb C1$. Applying
Proposition~\ref{prop:local} inductively with $\mathcal D=\mathcal D_{n-1}$ and $V=\mathbb C x_n$
yields an increasing sequence $(\mathcal D_n)_{n\geqslant0}$ of finite-dimensional
abelian subalgebras of $\mathcal M$ such that, for each $n\geqslant1$,
\[
  \lVert x_n-E_{\mathcal D_{n-1}}(x_n)\rVert_2\leqslant20\,\lVert x_n-E_{\mathcal P}(x_n)\rVert_2
\]
for every amenable von Neumann subalgebra $\mathcal P$ of $\mathcal M$ containing $\mathcal D_n$.
Define
\[
  \mathcal A=\left(\bigcup_{n\geqslant0}\mathcal D_n\right)''.
\]
Since $(\mathcal D_n)_{n\geqslant0}$ is increasing, $\mathcal A$ is an abelian von Neumann
subalgebra of $\mathcal M$ and hence is amenable. Let $\mathcal P$ be an amenable von
Neumann subalgebra of $\mathcal M$ containing $\mathcal A$. For every $n\geqslant1$,
the inclusions
\[
  \mathcal D_{n-1}\subseteq\mathcal D_n\subseteq\mathcal A\subseteq\mathcal P
\]
and the orthogonal projection property of $E_{\mathcal A}$ imply that
\begin{align*}
  \lVert x_n-E_{\mathcal A}(x_n)\rVert_2&\leqslant\lVert x_n-E_{\mathcal D_{n-1}}(x_n)\rVert_2\\
  &\leqslant20\,\lVert x_n-E_{\mathcal P}(x_n)\rVert_2.
\end{align*}
Since $I-E_{\mathcal A}$ and $I-E_{\mathcal P}$ are orthogonal projections on $L^2(\mathcal M)$,
both are continuous with respect to the $2$-norm. By density, the
preceding inequality extends to the operator norm unit ball of $\mathcal M$ and,
by homogeneity, to all of $\mathcal M$. Thus
\[
  \lVert x-E_{\mathcal A}(x)\rVert_2\leqslant20\,\lVert x-E_{\mathcal P}(x)\rVert_2\qquad(x\in\mathcal M).
\]
In particular, for every $x\in\mathcal P$,
\[
  \lVert x-E_{\mathcal A}(x)\rVert_2\leqslant20\,\lVert x-E_{\mathcal P}(x)\rVert_2=0.
\]
Hence $\mathcal P\subseteq\mathcal A$, and therefore $\mathcal P=\mathcal A$. This proves that $\mathcal A$
is maximal amenable in $\mathcal M$. Finally, every abelian von Neumann subalgebra
of $\mathcal M$ containing $\mathcal A$ is amenable and hence coincides with $\mathcal A$ by
maximal amenability. Consequently, $\mathcal A$ is a masa in $\mathcal M$.
\end{proof}

\section{Proof of Theorem~\ref{thm:nonseparable}}
For the proof of Theorem~\ref{thm:nonseparable}, we use the notation of \eqref{eq:tensor} and equip each $\mathcal M_J$ with the product trace. We first reduce to countably many tensor factors.

\begin{lemma}\label{lem:countable}
Suppose that $\mathcal N$ has separable predual and that $\mathcal A$ is a masa in $\mathcal M_I$. Then
there exists a countable subset $J\subseteq I$ such that
$\mathcal A_J=\mathcal A\cap\mathcal M_J$ is a masa in $\mathcal M_J$.
\end{lemma}

\begin{proof}
For each countable subset $K\subseteq I$, let
\[
  \mathcal A_K=\mathcal A\cap\mathcal M_K,\quad
  \mathcal B_K=\mathcal A_K'\cap\mathcal M_I.
\]
Every $x\in\mathcal M_I$ is the $2$-norm limit of a sequence $(x_m)$ of elements
with finite support. If $K$ is the union of their supports, then $K$ is
countable and $E_{\mathcal M_K}(x_m)=x_m$ for every $m$. Thus $E_{\mathcal M_K}(x)=x$,
so $x\in\mathcal M_K$. In particular, $\mathcal A=\bigcup_K\mathcal A_K$, and hence
\[
  \bigcap_K\mathcal B_K=\mathcal A'\cap\mathcal M_I=\mathcal A,
\]
where $K$ ranges over the countable subsets of $I$, ordered by inclusion.
The orthogonal projections $E_{\mathcal B_K}$ on $L^2(\mathcal M_I)$ form a decreasing net and hence converge strongly.
For $x\in\mathcal M_I$, let $y$ be the $L^2$-limit of $E_{\mathcal B_K}(x)$.
For every fixed $K_0$, the net eventually lies in the closed operator norm ball of radius $\lVert x\rVert$ in $\mathcal B_{K_0}$. By the ultraweak compactness of this ball, there exist a subnet $(E_{\mathcal B_{K_\alpha}}(x))_\alpha$ and an element
$b\in\mathcal B_{K_0}$ with $\lVert b\rVert\leqslant\lVert x\rVert$ such that $E_{\mathcal B_{K_\alpha}}(x)$ converges ultraweakly to $b$. For every $z\in\mathcal M_I$, we have
\[
  \tau(z^*y)
  =\lim_\alpha\tau\bigl(z^*E_{\mathcal B_{K_\alpha}}(x)\bigr)
  =\tau(z^*b).
\]
By the density of $\mathcal M_I$ in $L^2(\mathcal M_I)$,
we obtain $y=b\in\mathcal B_{K_0}$. Since $K_0$ is arbitrary,
\[
  y\in\bigcap_K\mathcal B_K=\mathcal A.
\]
Recall that whenever $\mathcal P\subseteq\mathcal Q$ are von Neumann subalgebras of $\mathcal M_I$,
the corresponding orthogonal projections satisfy
\[
  E_{\mathcal P}E_{\mathcal Q}=E_{\mathcal Q}E_{\mathcal P}=E_{\mathcal P}.
\]
Since $E_{\mathcal A}E_{\mathcal B_K}=E_{\mathcal A}$, we obtain
\[
  y=E_{\mathcal A}(y)=E_{\mathcal A}(x).
\]
By density, $E_{\mathcal B_K}$ converges strongly to $E_{\mathcal A}$ on $L^2(\mathcal M_I)$.
Let $J_0=\varnothing$ and suppose that a countable subset $J_n\subseteq I$ has been constructed.
Since $\mathcal N$ has separable predual and $J_n$ is countable, $L^2(\mathcal M_{J_n})$ is separable.
Fix a dense sequence $(\xi_j)_{j\geqslant1}$ in this space.
By strong convergence, we can recursively choose countable subsets $K_m$ of $I$ such that
$J_n\subseteq K_1\subseteq K_2\subseteq\cdots$ and
\[
  \max_{1\leqslant j\leqslant m}
  \lVert(E_{\mathcal B_{K_m}}-E_{\mathcal A})\xi_j\rVert_2<1/m.
\]
By density and uniform boundedness, $E_{\mathcal B_{K_m}}(x)\to E_{\mathcal A}(x)$ in $2$-norm for every $x\in\mathcal M_{J_n}$.
Let $J_{n+1}=\bigcup_{m\geqslant1}K_m$.
Since $\mathcal A\subseteq\mathcal B_{J_{n+1}}\subseteq\mathcal B_{K_m}$, we have
\[
  \lVert E_{\mathcal B_{J_{n+1}}}(x)-E_{\mathcal A}(x)\rVert_2
  \leqslant\lVert E_{\mathcal B_{K_m}}(x)-E_{\mathcal A}(x)\rVert_2\longrightarrow0
  \qquad(x\in\mathcal M_{J_n}).
\]
Thus $E_{\mathcal B_{J_{n+1}}}(x)=E_{\mathcal A}(x)$ for every $x\in\mathcal M_{J_n}$.
Let $J=\bigcup_{n\geqslant0}J_n$. Then $J$ is countable and
\[
  \mathcal A\subseteq\mathcal B_J\subseteq\mathcal B_{J_{n+1}}
  \qquad(n\geqslant0).
\]
It follows that
\[
  E_{\mathcal B_J}(x)=E_{\mathcal A}(x)\qquad
  \left(x\in\bigcup_{n\geqslant0}\mathcal M_{J_n}\right).
\]
Since $\mathcal M_J=(\bigcup_{n\geqslant0}\mathcal M_{J_n})''$, by the normality of conditional expectations, we have
\[
  E_{\mathcal B_J}|_{\mathcal M_J}=E_{\mathcal A}|_{\mathcal M_J}.
\]
Thus, for every $x\in\mathcal A_J'\cap\mathcal M_J$, we have
\[
  x=E_{\mathcal B_J}(x)=E_{\mathcal A}(x)
  \in\mathcal A\cap\mathcal M_J=\mathcal A_J.
\]
Hence $\mathcal A_J'\cap\mathcal M_J=\mathcal A_J$.
\end{proof}

For arbitrary index sets, we have the following result.

\begin{lemma}\label{lem:amenabletensor}
Let $\mathcal A$ be an abelian von Neumann algebra with a faithful normal tracial state. Then $\mathcal A\vnt\mathcal R_K$ is amenable for every set $K$.
\end{lemma}

\begin{proof}
Let $\mathcal T=\mathcal A\vnt\mathcal R_K$ and let $\mathfrak F$
be the family of subalgebras of the form
\[
  \mathcal L=\mathcal D\vnt\mathcal R_F,
\]
where $\mathcal D$ is a finite-dimensional unital $*$-subalgebra
of $\mathcal A$ and $F\subseteq K$ is finite subset. Since $\mathcal A$ is abelian, we know that any two finite-dimensional
subalgebras of $\mathcal A$ generate a finite-dimensional
subalgebra. Hence $\mathfrak F$ is directed by inclusion.
By spectral approximation in $\mathcal A$ and the density of
finite tensors in $L^2(\mathcal R_K)$, we have
\[
  \mathcal T=
  \left(\bigcup_{\mathcal L\in\mathfrak F}\mathcal L\right)''.
\]
Consequently,
\[
  \lim_{\mathcal L\in\mathfrak F}
  \lVert x-E_{\mathcal L}(x)\rVert_2=0
  \qquad (x\in\mathcal T).
\]
Each $\mathcal L\in\mathfrak F$ is finite-dimensional and hence it is amenable. By \cite[Proposition 10.2.2]{AP}, the conditional
expectation $E_{\mathcal L}:\mathcal T\to\mathcal L$ admits
a unital completely positive extension
\[
  \Phi_{\mathcal L}:\mathcal B(L^2(\mathcal T))
  \longrightarrow\mathcal L.
\]
Viewing each $\Phi_{\mathcal L}$ as a map into $\mathcal T$,
we have
\[
  \|\Phi_{\mathcal L}(X)\|\leq\|X\|
  \qquad (X\in\mathcal B(L^2(\mathcal T))).
\]
By the ultraweak compactness of the closed balls of $\mathcal T$
and Tychonoff's theorem, the net
$(\Phi_{\mathcal L})_{\mathcal L\in\mathfrak F}$ admits a subnet
converging pointwise ultraweakly to a unital completely positive map
\[
  \Phi:\mathcal B(L^2(\mathcal T))\longrightarrow\mathcal T.
\]
For every $x\in\mathcal T$, the net
$\Phi_{\mathcal L}(x)=E_{\mathcal L}(x)$ is uniformly bounded
in operator norm and converges to $x$ in the $2$-norm.
Hence it converges ultraweakly to $x$.
It follows that $\Phi|_{\mathcal T}=\mathrm{id}_{\mathcal T}$.
Thus $\Phi$ is a norm-one projection onto $\mathcal T$ and is
therefore a conditional expectation. This proves that $\mathcal T$ is amenable.
\end{proof}

\begin{proof}[Proof of Theorem~1.2]
For each finite subset $F\subseteq I$, $\mathcal M_F$ is a matrix
amplification of $\mathcal N$ and we have it is a factor.
Let $z\in\mathcal Z(\mathcal M_I)$. By the $\mathcal M_F$-bimodularity of $E_{\mathcal M_F}$, we have $E_{\mathcal M_F}(z)\in\mathcal Z(\mathcal M_F)=\mathbb C1$. Since $E_{\mathcal M_F}$ is trace-preserving, it follows that
\[
  E_{\mathcal M_F}(z)=\tau(z)1.
\]
As $F$ ranges over the finite subsets of $I$ directed by inclusion and the density of finite tensors in $L^2(\mathcal M_I)$, we have
\[
  \lim_{F\nearrow I}\|z-E_{\mathcal M_F}(z)\|_2=0.
\]
Thus $z=\tau(z)1$, and hence $\mathcal M_I$ is a factor. The product trace is a faithful normal tracial state on $\mathcal M_I$. Since $\mathcal M_I$ contains the diffuse factor $\mathcal N$, it is a type $\mathrm{II}_1$ factor. If $\mathcal M_I$ is amenable, the trace-preserving conditional expectation onto $\mathcal N$ implies that $\mathcal N$ is amenable, a contradiction. For $i\in I$, let $u_i$ be the copy of $\operatorname{diag}(1,-1)$ in the $i$th tensor factor and define $\varphi_i\in(\mathcal M_I)_*$ by
\[
  \varphi_i(x)=\tau(u_i^*x).
\]
Then $\varphi_i(u_j)=\delta_{ij}$. Hence, for $i\ne j$, we have
\[
  \lVert\varphi_i-\varphi_j\rVert
  \geqslant |(\varphi_i-\varphi_j)(u_i)|=1.
\]
Since $I$ is uncountable, the predual of $\mathcal M_I$ is nonseparable. Now let $\mathcal A$ be a masa in $\mathcal M_I$. By Lemma~\ref{lem:countable}, there is a countable set $J\subseteq I$ such that $\mathcal A_J=\mathcal A\cap\mathcal M_J$ is a masa in $\mathcal M_J$.
Let $K=I\setminus J$ and identify $\mathcal M_I$ with $\mathcal M_J\mathbin{\bar\otimes}\mathcal R_K$.
Let $\mathcal T=\mathcal A_J\vnt\mathcal R_K$. We claim that
\[
  \mathcal A_J'\cap\mathcal M_I=\mathcal T.
\]
Since $\mathcal A_J$ is abelian, the inclusion
$\mathcal T\subseteq\mathcal A_J'\cap\mathcal M_I$ is immediate.
For the reverse inclusion, let $x\in\mathcal A_J'\cap\mathcal M_I$. For each finite subset $F\subseteq K$, write
\[
  x_F:=E_{\mathcal M_{J\cup F}}(x)
  =\sum_{r,s}x_{rs}^{(F)}\otimes e_{rs},
\]
where $(e_{rs})$ is a system of matrix units for $\mathcal R_F$
and $x_{rs}^{(F)}\in\mathcal M_J$. By the $\mathcal A_J$-bimodularity of $E_{\mathcal M_{J\cup F}}$, $x_F$ commutes with $\mathcal A_J\otimes1$. Comparing matrix coefficients and $\mathcal A_J$ in $\mathcal M_J$ is maximal abelian, we have
\[
  x_{rs}^{(F)}\in\mathcal A_J'\cap\mathcal M_J
  =\mathcal A_J
  \quad\text{for all }r,s,
\]
Hence
\[
  x_F\in\mathcal A_J\vnt\mathcal R_F\subseteq\mathcal T.
\]
Since $\mathcal M_{J\cup F}$ increases to $\mathcal M_I$ as $F$ ranges over the finite subsets of $K$, we have
\[
  \lVert x-E_{\mathcal T}(x)\rVert_2
  \leqslant\lVert x-x_F\rVert_2
  \longrightarrow0
  \qquad(F\nearrow K).
\]
Thus $x\in\mathcal T$, proving the claim. Since $\mathcal A$ is abelian and contains $\mathcal A_J$, we have $\mathcal A\subseteq\mathcal T$. By Lemma~\ref{lem:amenabletensor},
$\mathcal T$ is amenable. Moreover, $K$ is nonempty because $I$ is uncountable and $J$ is countable. Thus $\mathcal T$ contains a unital copy of $M_2(\mathbb C)$ and is therefore nonabelian. It follows that
\[
  \mathcal A\subsetneq\mathcal A_J\mathbin{\bar\otimes}\mathcal R_{I\setminus J}.
\]
Thus every masa in $\mathcal M_I$ is properly contained in a nonabelian amenable von Neumann subalgebra of $\mathcal M_I$.
In particular, no masa in $\mathcal M_I$ is maximal amenable.
\end{proof}

\section*{AI use declaration}
The development and refinement of the mathematical arguments
in this manuscript benefited from ChatGPT. All AI-assisted contributions have been carefully reviewed and verified by the author, who take full responsibility for the content of the manuscript.

\end{document}